\documentclass[12pt, a4paper, reqno]{amsart}

\usepackage{amsmath, amssymb, amsthm, mathtools, kotex}
\usepackage[T1]{fontenc}
\usepackage[utf8]{inputenc}
\usepackage[all]{xy}
\usepackage[
  margin=1.5cm,
  includefoot,
  footskip=30pt,
  ]{geometry}
\usepackage{xcolor}
\usepackage[colorlinks=true,citecolor=cyan,linkcolor=magenta, urlcolor=violet, filecolor=green, backref=page]{hyperref}
\usepackage{indentfirst}

\newcommand{\cO}{\mathcal{O}}
\newcommand{\cP}{\mathcal{P}}

\newcommand{\bA}{\mathbb{A}}

\newcommand{\bF}{\mathbb{F}}

\newcommand{\bP}{\mathbb{P}}
\newcommand{\bQ}{\mathbb{Q}}
\newcommand{\bR}{\mathbb{R}}

\newcommand{\bZ}{\mathbb{Z}}

\DeclareMathOperator{\Spec}{Spec}

\theoremstyle{plain}
\newtheorem{theorem}{Theorem}[section]
\newtheorem{lemma}[theorem]{Lemma}
\newtheorem{proposition}[theorem]{Proposition}

\newtheorem{conjecture}[theorem]{Conjecture}

\theoremstyle{definition} 

\theoremstyle{remark} 

\DeclareFontFamily{U}{wncy}{}
\DeclareFontShape{U}{wncy}{m}{n}{<->wncyr10}{}
\DeclareSymbolFont{mcy}{U}{wncy}{m}{n}
\DeclareMathSymbol{\Sha}{\mathord}{mcy}{"58}

\newcommand{\lp}{\left(}
\newcommand{\rp}{\right)}

\newcommand{\lbrb}[1]{\lp #1 \rp}
\newcommand{\lcrc}[1]{\left\{ #1 \right\}}

\DeclareMathOperator{\rad}{rad}
\DeclareMathOperator{\vol}{vol}

\title[Counting elliptic curves by conductor]{Counting elliptic curves over \texorpdfstring{$\bQ$}{Q} by conductor}
\author{Keunyoung Jeong}
\address{Department of Mathematics Education, Chonnam National University, 77, Yongbong-ro, Buk-gu, Gwangju 61186, Korea}
\email{keunyoung@jnu.ac.kr}

\author{Gyeongwon Oh}
\address{Department of Mathematics Education, Chonnam National University, 77, Yongbong-ro, Buk-gu, Gwangju 61186, Korea}
\email{wongyeong90@jnu.ac.kr}

\author{Junyeong Park}
\address{Department of Mathematics Education, Chonnam National University, 77, Yongbong-ro, Buk-gu, Gwangju 61186, Korea}
\email{junyeongp@gmail.com}

\begin{document}

\begin{abstract}
We observe that Vojta's truncated height inequality, a proof of which has recently been announced by OpenAI, implies an asymptotic formula for the number of $\bQ$-isomorphism classes of elliptic curves of conductor less than $X$.
More precisely, this number is $cX^{5/6}+O_\epsilon(X^{7/9+\epsilon})$ for every $\epsilon>0$, where $c$ is an explicit positive constant.
\end{abstract}

\maketitle

\section{Introduction}

Important progress has been made in bounding the average algebraic and analytic ranks of elliptic curves ordered by naive height \cite{BS, You}.
It may be more natural to order elliptic curves by conductor.
However, even the asymptotic formula for the number of $\bQ$-isomorphism classes of elliptic curves with bounded conductor was previously unknown.
Let $N_E$ denote the conductor of an elliptic curve $E/\bQ$, let $[E]$ be the $\bQ$-isomorphism class of $E$, and let
\begin{align*}
 N(X)\coloneqq \#\{[E]:N_E<X\}.
\end{align*}
The previously known bounds $X^{5/6} \ll N(X) \ll X^{1 + \epsilon}$ for any $\epsilon > 0$ are due to Fouvry--Nair--Tenenbaum \cite{FNT} for the lower bound, and Duke--Kowalski for the upper bound \cite{DK}.
Watkins predicted the asymptotic formula $N(X)\sim cX^{5/6}$ for some positive constant $c$ \cite[Heuristic~4.1]{Wat08}.
Shankar, Shankar and Wang proved an asymptotic formula of order $X^{5/6}$ for large subfamilies, including one with good reduction at $2,3$, a small $j$-invariant condition and the Szpiro quotient at most $\kappa$, $1<\kappa<7/4$ \cite[Theorem~1.1]{SSW21}. 
Recently, Cowan studied the distribution of conductors in height boxes \cite[Theorems~1.7 and 1.9]{Cow25}.
Our main theorem is the following.

\begin{theorem}\label{thm:main}
Assume Vojta's conjecture in its truncated form for rational points over $\bQ$ \cite[Conjecture~2.3]{Voj98abcProduct} (see Conjecture~\ref{conj:vojta}).
For every $\epsilon>0$, as $X\to\infty$,
\begin{align*}
    N(X)=c X^{5/6}+O_\epsilon(X^{7/9+\epsilon})
\end{align*}
where $c$ is the positive constant given by \eqref{eq:constant}.
\end{theorem}

For integers $A, B \in \bZ$, let 
\begin{align*}
 E_{A,B}:\ y^2=x^3+Ax+B,\quad F(A,B)\coloneqq 4A^3+27B^2\ne0,\quad
 H(A,B)\coloneqq \max(4|A|^3,27B^2).
\end{align*}
We take $A,B\in\bZ$ \emph{primitive}, meaning that no prime satisfies both $p^4\mid A$ and $p^6\mid B$. 
Every isomorphism class of elliptic curves has a unique such pair, and we set $H(E)\coloneqq H(A,B)$ for this pair. 

As observed by Shankar, Shankar, and Wang \cite[p.~1539]{SSW21}, difficulties in counting elliptic curves by conductor arise when the height is large relative to the discriminant or when the discriminant is large relative to the conductor.
In their work, the former difficulty is avoided by imposing the condition $|j(E)|\ll\log|\Delta(E)|$.
Recently, Chan and Koymans \cite{CK26} considered the problem of counting elliptic curves by minimal discriminant, which is related to the former difficulty.

In the present paper, we address both difficulties simultaneously by establishing an upper bound for the number of elliptic curves with bounded conductor and large ratio $H(E)/N_E$ (cf. Proposition~\ref{prop:tails}).
The key geometric input is Vojta's truncated height inequality, a proof of which has recently been announced by OpenAI \cite[Theorem~A]{OpenAIVojta}.
We apply this inequality to an iterated blowup of $(\bP^1)^n$ associated with the diagonal and its intersections with the boundary.
This application yields a spacing estimate for rational points (cf. Lemma~\ref{lem:relative-spacing}), which we use to establish the convergence of the weighted sum over elliptic curves in Proposition~\ref{prop:moment}.
The desired upper bound then follows from the convergence of this moment.

\smallskip

\textbf{Acknowledgements.}
Keunyoung Jeong and Gyeongwon Oh were supported by the National Research Foundation of Korea (NRF) grant funded by the Korean government (MSIT) (RS-2024-00341372 and RS-2024-00415601). 
Junyeong Park was supported by Basic Science Research Program through the National Research Foundation of Korea (NRF) funded by the Ministry of Education (\mbox{RS-2024-00449679}) and the National Research Foundation of Korea (NRF) grant funded by the Korean government (MSIT) (\mbox{RS-2024-00415601}).

\smallskip 

\textbf{AI disclosure.} 
Over the past few months, the authors had been using ChatGPT to investigate whether the $abc$ conjecture implies an upper bound of the form $N(X)\ll X^{1-\eta}$ for some $\eta>0$.
Following OpenAI's announcement of its result on Vojta's conjecture, ChatGPT observed that the substantially stronger asymptotic formula stated in Theorem~\ref{thm:main} could be derived from this result.
The initial draft of this paper, including the proof, was generated by ChatGPT 6.3.
The authors subsequently worked through the proof, checked the details of the argument, and revised the manuscript.

\section{Vojta's conjecture}\label{sec:spacing}
Let $K$ be a number field and let $S$ be a finite set of places of $K$ containing the archimedean places. For a proper variety $W/K$ and a divisor $D$ on $W$, choose a proper model $\mathcal W$ over $\mathcal O_{K,S_0}$ for a finite set $S_0\supseteq S$, and let $\mathcal D$ be the closure of $D$ in $\mathcal W$. For $P\in(W\setminus D)(\overline K)$ and $F=K(P)$, put
\[
 d(F)\coloneqq\frac{\log|\operatorname{Disc}(F)|}{[F:\bQ]},\qquad
 N_S^{(1)}(D,P)\coloneqq\frac{1}{[F:\bQ]}
 \sum_{\substack{w\nmid S_0\\\overline P_w\in\mathcal D(\kappa(w))}}\log|\kappa(w)|.
\]
For each finite place $w$ of $F$ away from $S_0$, let $\kappa(w)$ be its residue field and $\overline P_w$ the reduction of $P$ at $w$.
For an adelically metrized line bundle $M$, the absolute logarithmic Weil height is
\[
 h_M(P)=-\frac{1}{[F:\bQ]}\sum_w [F_w:\bQ_{v(w)}]\log\|\xi\|_w.
\]
Here $w$ runs over all places of $F$, $v(w)$ is the place of $\bQ$ below $w$, and $0\ne\xi\in M_P$. The norm uses the absolute value extending the usual one on $\bQ_{v(w)}$.

For an effective Cartier divisor $A$ on $W$, choose an adelic metric on $\mathcal O_W(A)$ and let $s_A$ be its canonical section with divisor $A$. For $P\notin A$, the local Weil function is $\lambda_{w,A}(P)\coloneqq-\log\|s_A(P)\|_w$. Taking $\xi=s_A(P)$ in the height formula gives $h_A(P)\coloneqq h_{\mathcal O_W(A)}(P)$ as the weighted sum of these local functions.

\begin{conjecture}\label{conj:vojta}
\cite[Conjecture~2.3, (2.3.1)]{Voj98abcProduct}
Let $W/K$ be smooth, proper and integral with canonical divisor $K_W$. Let $D$ be a reduced divisor with geometric normal crossings and $L$ a big line bundle. Given an integer $r\ge1$ and $\eta>0$, there is a proper closed $Z\subset W$ containing $D$ such that
\[
 h_{K_W+D}(P)\le N_S^{(1)}(D,P)+d(K(P))-d(K)+\eta h_L(P)+O(1)
\]
for all $P\in(W\setminus Z)(\overline K)$ with $[K(P):K]\le r$.
\end{conjecture}

\begin{theorem}\label{thm:openai-vojta}
\cite[Theorem~A, (1.1)]{OpenAIVojta}
Let $W/K$ be smooth, proper and integral, let $D$ be a reduced divisor with geometric normal crossings, possibly empty, and let $L$ be a big line bundle. Given $S$, the model $(\mathcal W,\mathcal D)$, height presentations, an integer $r\ge1$, and a rational $\eta>0$, one can compute a proper closed $K$-subset $Z\subset W$ containing $D$ and an integer $C>0$ such that
\[
 h_{K_W+D}(P)\le N_S^{(1)}(D,P)+d(K(P))+\eta h_L(P)+C
\]
for all $P\in(W\setminus Z)(\overline K)$ with $[K(P):K]\le r$. If $\dim W>0$, one may prescribe the integer $C$ in advance and allow $Z$ to depend on it.
\end{theorem} 

Put $U\coloneqq \bQ\setminus\{0,1\}$. For $u=a/b\in U$ in lowest terms define the multiplicative height $H_{\bP^1}(u)$, its logarithm $h(u)$, and the radical $R(u)$ by
\begin{align*}
 H_{\bP^1}(u)\coloneqq \max(|a|,|b|),\qquad h(u)\coloneqq \log H_{\bP^1}(u),\qquad
 R(u)\coloneqq \rad|ab(a-b)|.
\end{align*}
Here $\rad$ denotes the product of the distinct prime divisors.

\begin{lemma}\label{lem:relative-spacing}
Let $n\ge3$ be an integer and let $\eta>0$ be rational.
There exists a proper closed subset $Z\subset(\bP^1)^n$ such that for every
$\mathbf u=(u_1,\ldots,u_n)\in(\bQ\cap(0,1/2])^n\setminus Z$ we have
\[
 \left(1-\frac{m}{M}\right)^{n-1}
 \gg_{n,\eta}\prod_{i=1}^n\frac{H_{\bP^1}(u_i)^{1-\eta}}{R(u_i)},
\]
where $m\coloneqq\min_i u_i$ and $M\coloneqq\max_i u_i$.
\end{lemma}
\begin{proof}
Let $\Delta=\{(x,\ldots,x)\mid x\in\bP^1\}$ be the diagonal in $V\coloneqq(\bP^1)^n$. We apply Theorem~\ref{thm:openai-vojta} to an iterated blowup of $V$ on which an exceptional divisor over $\Delta$ has $-\log(1-m/M)+O(1)$ as its local Weil function at the real place.

For the projections $\operatorname{pr}_i\colon V\to\bP^1$, put
\[
 D_0\coloneqq\sum_{i=1}^n\operatorname{pr}_i^*([0]+[1]+[\infty]),
 \qquad q_c\coloneqq(c,\ldots,c)\quad(c=0,1,\infty).
\]
The diagonal $\Delta$ meets $D_0$ precisely at the three points $q_c$. If we were to blow up $V$ directly along $\Delta$, the strict and total transforms of each component of $D_0$ would coincide, since no component contains $\Delta$. Thus the strict transforms of the $n$ components through $q_c$ and the exceptional divisor would all contain the fibre over $q_c$. These $n+1$ divisors cannot have normal crossings in dimension~$n$.

We therefore first blow up $V$ at $q_0,q_1,q_\infty$ and then blow up the strict transform $\Delta'$ of $\Delta$. Denoting these blowups by $\alpha$ and $\beta$, respectively, we obtain the commutative diagram
\[
 \xymatrix@C=17mm@R=7mm{
 G \ar@{^{(}->}[d] \ar[r] &
 \Delta' \ar@{^{(}->}[d] \ar[r]^{\sim} &
 \Delta \ar@{^{(}->}[d] \\
 W \ar[r]_{\beta} & V_1 \ar[r]_{\alpha} & V .
 }
\]
The left square is Cartesian and $G$ is the exceptional divisor of $\beta$.
Since $q_0+q_1+q_\infty$ is an effective Cartier divisor on $\Delta$,
the blowup $\alpha|_{\Delta'}\colon\Delta'\to\Delta$ is an isomorphism.
Thus both centres are smooth and $W$ is smooth, projective and integral.
Write $\pi\coloneqq\alpha\circ\beta$ and put
\[
 D_1\coloneqq(\alpha^{-1}D_0)_{\mathrm{red}},\qquad
 D\coloneqq(\pi^{-1}D_0)_{\mathrm{red}}+G,\qquad
 L\coloneqq\pi^*\cO_V(1,\ldots,1).
\]

Let $E$ be the reduced exceptional divisor of $\alpha$. Fix $c\in\{0,1,\infty\}$ and choose an affine coordinate $t$ on $\bP^1$ vanishing at $c$.
Restrict $t$ to an open neighbourhood of $c$ containing neither of the other two marked points.
In the coordinates $t_i\coloneqq\operatorname{pr}_i^*t$ at $q_c$, the divisor $D_0$ has equation $\prod_{i=1}^n t_i=0$.
We use the same notation for local functions and their pullbacks under $\alpha$ and $\beta$.

On the chart of $\alpha$ given by $t_j=z$ and $t_i=zw_i$ for $i\ne j$, $E$ has equation $z=0$ and we have
\[
 \prod_{i=1}^n t_i=z^n\prod_{i\ne j}w_i,\qquad
 t_i-t_j=z(w_i-1)\quad(i\ne j).
\]
Hence $D_1$ is given by $z\prod_{i\ne j}w_i=0$ and $\Delta'$ by $w_i=1$ for $i\ne j$. In this chart $\Delta'$ meets only the component $z=0$ of $D_1$ and does so transversely.
For $k\ne j$, consider the chart of $\beta$ given by
\[
 w_k-1=y,\qquad w_i-1=yv_i\quad(i\ne j,k).
\]
Here $G$ and $\beta^*E$ have equations $y=0$ and $z=0$, respectively. Since each $w_i$ restricts to $1$ on $G$, the equation of $D$ near $G$ over $q_c$ is $zy=0$.
Over $\Delta\setminus\{q_0,q_1,q_\infty\}$ the only component of $D$
is $G$, and off $G$ the morphism $\beta$ is an isomorphism onto
$V_1\setminus\Delta'$. Thus $D$ has simple normal crossings.

The Jacobian determinants of $\alpha$ and $\beta$ in the above charts
are $z^{n-1}$ and $y^{n-2}$ up to sign.
Since $D_0$ has multiplicity $n$ at each $q_c$ and
$\Delta'\not\subset D_1$, we obtain
\[
 \begin{aligned}
 K_{V_1}&\sim\alpha^*K_V+(n-1)E, &\qquad D_1&=\alpha^*D_0-(n-1)E,\\
 K_W&\sim\beta^*K_{V_1}+(n-2)G, & D&=\beta^*D_1+G.
 \end{aligned}
\]
Together with the formula for the canonical bundle of a product, this gives
\begin{align*}
 K_W+D&\sim\beta^*(K_{V_1}+D_1)+(n-1)G\sim\pi^*(K_V+D_0)+(n-1)G,\\
 K_V+D_0&\sim\sum_{i=1}^n\operatorname{pr}_i^*\bigl(K_{\bP^1}+[0]+[1]+[\infty]\bigr).
\end{align*}
Since $K_{\bP^1}+[0]+[1]+[\infty]$ has degree one, we have
\[
 \cO_V(K_V+D_0)\simeq\cO_V(1,\ldots,1),\qquad
 \cO_W(K_W+D)\simeq L\otimes\cO_W((n-1)G).
\]
The line bundle $\cO_V(1,\ldots,1)$ is very ample by the Segre
embedding \cite[Tag~01WD]{Stacks}. Since $\pi$ is birational,
the pullback $L$ is big \cite[4.2]{Gub08}.

Perform the same blowups over $\bZ$, starting with the three disjoint
sections $q_c$ of $\mathcal V\coloneqq(\bP^1_{\bZ})^n$.
Write $\Pi\colon\mathcal W\to\mathcal V$ for the composite morphism,
$\mathcal G$ for the second exceptional divisor, and
$\mathcal D_0,\mathcal D$ for the closures of $D_0,D$, respectively.
We equip $\cO_W(G)$ with the model metric induced by
$\cO_{\mathcal W}(\mathcal G)$ at each finite place and a continuous
metric at the real place.
Apply Theorem~\ref{thm:openai-vojta} to $(W,D,L)$ with the model
$(\mathcal W,\mathcal D)$, $K=\bQ$, $S=S_0=\{\infty\}$ and $r=1$.
Since $d(\bQ)=0$, there are a proper closed subset $Z_W\subset W$
containing $D$ and a constant $C$ such that
\begin{equation}\label{eq:vojta}
 h_{K_W+D}(P)\le N_{\{\infty\}}^{(1)}(D,P)+\eta h_L(P)+C
 \qquad(P\in(W\setminus Z_W)(\bQ)).
\end{equation}
Put $Z\coloneqq D_0\cup\Delta\cup\pi(Z_W)$.
The image $\pi(Z_W)$ is closed by properness and has dimension at most
$\dim Z_W<n$. Hence $Z$ is a proper closed subset of $V$.

Fix $\mathbf u\in(\bQ\cap(0,1/2])^n\setminus Z$.
Since $\pi$ is an isomorphism over $V\setminus\Delta$, there is a unique
$P\in(W\setminus Z_W)(\bQ)$ with $\pi(P)=\mathbf u$.
By additivity and functoriality of heights,
\[
 h_{K_W+D}(P)-\eta h_L(P)
 =(1-\eta)h_L(P)+(n-1)h_G(P)+O(1)
 =(1-\eta)\sum_{i=1}^n h(u_i)+(n-1)h_G(P)+O(1).
\]

Since $\mathcal W$ is proper over $\bZ$, the valuative criterion
\cite[Tag~0BX5]{Stacks} gives, for each prime $p$, a unique extension
$\mathcal P_p\colon\Spec\bZ_p\to\mathcal W$ of $P\in W(\bQ_p)$.
By definition, a generator $e$ of the $\bZ_p$-lattice
$\mathcal P_p^*\cO_{\mathcal W}(\mathcal G)$ has norm one.
Write $s_G(P)=ae$ with $0\ne a\in\bZ_p$.
Then $\|s_G(P)\|_p=p^{-v_p(a)}$ and $\lambda_{p,G}(P)=v_p(a)\log p$,
where $v_p(a)>0$ if and only if
$\overline P_p\in\mathcal G(\bF_p)$.

Write $u_i=a_i/b_i$ in lowest terms.
Since $\Pi^{-1}\mathcal D_0\cup\mathcal G$ is closed and contains $D$,
it contains $\mathcal D$.
If $\overline P_p\in\mathcal D(\bF_p)$, then either
$\Pi(\overline P_p)=\overline{\mathbf u}_p\in\mathcal D_0(\bF_p)$,
so that $p\mid a_i b_i(a_i-b_i)$ for some $i$, or
$\overline P_p\in\mathcal G(\bF_p)$, in which case
$\lambda_{p,G}(P)\ge\log p$.
Since each prime is counted at most once and $\lambda_{p,G}(P)\ge0$ for every $p$, we obtain
\[
 N_{\{\infty\}}^{(1)}(D,P)
 \le\sum_{i=1}^n\log R(u_i)+\sum_p\lambda_{p,G}(P)
 \le\sum_{i=1}^n\log R(u_i)+(n-1)\bigl(h_G(P)-\lambda_{\infty,G}(P)\bigr).
\]
Substituting in \eqref{eq:vojta} and cancelling $(n-1)h_G(P)$ on both sides gives
\begin{equation}\label{eq:diagonal}
 (n-1)\lambda_{\infty,G}(P)
 \le\sum_{i=1}^n\bigl(\log R(u_i)-(1-\eta)h(u_i)\bigr)+O(1).
\end{equation}

It remains to compute $\lambda_{\infty,G}(P)$.
Choose $j,k$ such that $u_j=M$ and $u_k=m$. Since $\mathbf u\notin\Delta$,
we have $m<M$. Over $(\bA^1\setminus\{1\})^n$ take $t_i$ to be the
usual affine coordinates. In the charts at $q_0$ corresponding to $j$
and $k$ above, the coordinates of $P$ are
\[
 z=M,\qquad y=\frac{u_k}{u_j}-1=\frac{m-M}{M},\qquad
 v_i=\frac{u_i-u_j}{u_k-u_j}=\frac{M-u_i}{M-m}\quad(i\ne j,k).
\]
Thus $P$ lies in the compact subset of this chart given by
\[
 0\le z\le\frac12,\qquad -1\le y\le0,\qquad 0\le v_i\le1.
\]
Indeed, $t_j=z$, $t_k=z(1+y)$ and
$t_i=z(1+yv_i)$ all lie in $[0,1/2]$ on this subset.
Write $s_G=ye$ for a local frame $e$ of $\cO_W(G)$ on the chart.
The norm $\|e\|_\infty$ is bounded above and away from zero on the
compact subset. As there are only finitely many choices of $j,k$, we have
\[
 \lambda_{\infty,G}(P)=-\log|y|-\log\|e(P)\|_\infty
 =-\log\left(1-\frac{m}{M}\right)+O(1)
\]
uniformly in $\mathbf u$. Substituting in \eqref{eq:diagonal} gives
\[
 (n-1)\log\left(1-\frac{m}{M}\right)
 \ge\sum_{i=1}^n\bigl((1-\eta)h(u_i)-\log R(u_i)\bigr)-O_{n,\eta}(1).
\]
Exponentiating proves the lemma.
\end{proof}

\begin{lemma}\label{lem:spacing}
For $0<\tau<1/2$ put
\begin{align*}
 W_\tau(u)\coloneqq \frac{R(u)}{H_{\bP^1}(u)^{1-2\tau}}.
\end{align*}
Then for every $s>1$,
\begin{equation*}
                  \sum_{u\in U}W_\tau(u)^{-s}<\infty.
\end{equation*}
\end{lemma}
\begin{proof}
Fix $s>1$ and choose an integer $n\ge3$ such that $\alpha\coloneqq n/(n-1)<s$.
We first show that it suffices to establish the counting estimate
\begin{equation}\label{eq:W-count}
 \#\{u\in U:W_\tau(u)\le Y\}\ll_{n,\tau}Y^\alpha
 \qquad(Y\ge1).
\end{equation}
Indeed, assuming \eqref{eq:W-count}, there are only finitely many $u\in U$ with $W_\tau(u)\le1$.
For the remaining terms, dyadic summation gives
\begin{align*}
 \sum_{\substack{u\in U\\W_\tau(u)>1}}W_\tau(u)^{-s}
 &=\sum_{k\ge0}\sum_{\substack{u\in U\\2^k<W_\tau(u)\le2^{k+1}}}W_\tau(u)^{-s} \le\sum_{k\ge0}2^{-ks}\#\{u\in U:W_\tau(u)\le2^{k+1}\}
 \ll_{n,\tau}\sum_{k\ge0}2^{-k(s-\alpha)},
\end{align*}
which is finite since $s>\alpha$.

We now prove \eqref{eq:W-count}.
Since $W_\tau(u)$ is nondecreasing in $\tau$, we may assume that $\tau$ is rational.
Put
\begin{align*}
 T(Y)\coloneqq\{u\in U\cap(0,1/2]:W_\tau(u)\le Y\}.
\end{align*}
We use the symmetries of $U$ to reduce \eqref{eq:W-count} to the estimate
\begin{align*}
 \#T(Y)\ll_{n,\tau}Y^\alpha.
\end{align*}
The automorphisms $u\mapsto 1-u$ and $u\mapsto 1/u$ of $\bP^1$ generate a group $\Gamma$ isomorphic to $S_3$.
Indeed, they induce two distinct transpositions of $\{0,1,\infty\}$, and an automorphism fixing all three points is the identity.
Every $\Gamma$-orbit in $U$ meets $(0,1/2]$.
If $u<0$, the map $u\mapsto u/(u-1)$ in $\Gamma$ sends it into $(0,1)$, and if $u>1$, so does $u\mapsto 1/u$.
For a point in $(1/2,1)$, we further apply $u\mapsto 1-u$.

For $u=a/b$ in lowest terms, the pairs $(b-a,b)$ and $(b,a)$ representing $1-u$ and $1/u$, respectively, are also coprime.
Both generators permute $|a|,|b|,|a-b|$, so $R(g(u))=R(u)$ for every $g\in\Gamma$.
Each of these three numbers is at most $2H_{\bP^1}(u)$, so $H_{\bP^1}(g(u))\le 2H_{\bP^1}(u)$.
Applying the same bound to $g^{-1}$ gives $H_{\bP^1}(g(u))\ge H_{\bP^1}(u)/2$.
Since $0<1-2\tau<1$, we obtain
\begin{align*}
 W_\tau(g(u))
 &=\frac{R(u)}{H_{\bP^1}(g(u))^{1-2\tau}}
 \le\frac{R(u)}{(H_{\bP^1}(u)/2)^{1-2\tau}}
 =2^{1-2\tau}W_\tau(u)\le 2W_\tau(u).
\end{align*}
Each orbit contributing to the count on $U$ contains a point of $T(2Y)$ and has at most six elements.
Hence
\begin{align*}
 \#\{u\in U:W_\tau(u)\le Y\}\le 6\,\#T(2Y).
\end{align*}
It therefore suffices to prove that $\#T(Y)\ll_{n,\tau}Y^\alpha$ for $Y\ge1$.

To bound $\#T(Y)$, apply Lemma~\ref{lem:relative-spacing} with $\eta=\tau$.
The resulting proper closed subset $Z\subset(\bP^1)^n$ is independent of $Y$.
For $\mathbf u=(u_1,\ldots,u_n)\in T(Y)^n\setminus Z$, put $m\coloneqq\min_i u_i$ and $M\coloneqq\max_i u_i$.
Writing $u_i=a_i/b_i$ in lowest terms with $b_i>0$, we have $1\le a_i<b_i$ since $u_i\in(0,1/2]$.
Hence $H_{\bP^1}(u_i)=b_i\ge1/u_i\ge1/M$.
Since $W_\tau(u_i)\le Y$, Lemma~\ref{lem:relative-spacing} gives
\begin{align*}
 \left(1-\frac{m}{M}\right)^{n-1}
 &\gg_{n,\tau}\prod_{i=1}^n\frac{H_{\bP^1}(u_i)^{1-\tau}}{R(u_i)}
 =\prod_{i=1}^n\frac{H_{\bP^1}(u_i)^\tau}{W_\tau(u_i)}
 \ge \frac{1}{Y^nM^{n\tau}}.
\end{align*}
In particular, we obtain
\begin{align*}
 M-m\gg_{n,\tau}Y^{-\alpha}M^{1-\alpha\tau}.
\end{align*}
Since $\alpha\tau<1$, this lower bound tends to zero as $M\to0$.
To obtain a spacing estimate independent of $M$, we consider the difference $M^\tau-m^\tau$.
By concavity of $x^\tau$, we have $1-x^\tau\ge\tau(1-x)$ for $0\le x\le1$.
Applying this with $x=m/M$ and using the preceding estimate, we obtain
\begin{align*}
 (M^\tau-m^\tau)^{n-1}
 &\ge \tau^{n-1}M^{(n-1)\tau}\left(1-\frac{m}{M}\right)^{n-1} \gg_{n,\tau}M^{-\tau}Y^{-n}\ge Y^{-n}.
\end{align*}
Thus there exists a constant $c_{n,\tau}>0$ depending only on $n$ and $\tau$ such that
\begin{align*}
 \max_i u_i^\tau-\min_i u_i^\tau\ge c_{n,\tau}Y^{-\alpha}
\end{align*}
for every $(u_1,\ldots,u_n)\in T(Y)^n\setminus Z$.

Since $u^\tau\in[0,1]$ for every $u\in T(Y)$, we partition $[0,1]$ into $O_{n,\tau}(Y^\alpha)$ intervals of length less than $c_{n,\tau}Y^{-\alpha}$.
For each such interval $I$, put
\begin{align*}
 T_I\coloneqq\{u\in T(Y):u^\tau\in I\}.
\end{align*}
Every tuple $(u_1,\ldots,u_n)\in T_I^n$ satisfies $\max_i u_i^\tau-\min_i u_i^\tau<c_{n,\tau}Y^{-\alpha}.$
Consequently, the preceding lower bound implies that $T_I^n\subset Z$.

Since the number of intervals in the partition is $O_{n,\tau}(Y^\alpha)$, it suffices to show that $\#T_I$ is bounded independently of $Y$ and $I$.
Since $Z\subsetneq(\bP^1)^n$ is a proper closed subset, there exists a nonzero polynomial $f\in\bQ[x_1,\ldots,x_n]$ vanishing on $Z\cap\bA^n$.
Put $J\coloneqq\max_{1\le i\le n}\deg_{x_i}f$.
Since $Z$ depends only on $n$ and $\tau$, we may choose $f$, and hence $J$, independently of $Y$ and $I$.

We claim that $\#T_I\le J$.
Suppose otherwise.
For every $(u_2,\ldots,u_n)\in T_I^{n-1}$, the polynomial $f(x_1,u_2,\ldots,u_n)$ in $x_1$ has degree at most $J$ and vanishes at every point of $T_I$, since $T_I^n\subset Z$.
It therefore vanishes identically as a polynomial in $x_1$.
Thus each coefficient of $f$ in $x_1$ vanishes on $T_I^{n-1}$.
Repeating this argument in the remaining variables forces $f=0$, a contradiction.

Summing over the intervals in the partition, we obtain
\begin{align*}
 \#T(Y)=\sum_I\#T_I\le J\sum_I1\ll_{n,\tau}Y^\alpha.
\end{align*}
It follows that
\begin{align*}
 \#\{u\in U:W_\tau(u)\le Y\}\le6\,\#T(2Y)\ll_{n,\tau}Y^\alpha.
\end{align*}
This proves \eqref{eq:W-count} and hence the lemma.
\end{proof}

\section{Height estimates in terms of the conductor}
Write $f_p\coloneqq v_p(N_E)$. For $p\ge5$ the primitive short equation is minimal, and the local rule \cite[Table~4.1]{Cow25} is
\begin{equation}\label{eq:tame}
 f_p=\begin{cases}
       0 & p\nmid F,\\
       1 & p\mid F,\ p\nmid AB,\\
       2 & p\mid A,\ p\mid B .
     \end{cases}
\end{equation}
Indeed, if $p$ divides $F$ and one coefficient, it divides both. For $AB\ne0$ set
\begin{align*}
 u\coloneqq -\frac{4A^3}{27B^2},\qquad g\coloneqq \gcd(4|A|^3,27B^2),\qquad
 t\coloneqq \prod_{p^2\mid A,\ p^3\mid B}p,\qquad
 d\coloneqq \prod_{\substack{p\mid t\\p\nmid 6R(u)}}p .
\end{align*}
Then $u\in U$, $j(E)/1728=u/(u-1)$ and $H(E)=gH_{\bP^1}(u)$. 
Moreover, by the definition of $R(u)$,
\begin{align*}
 R(u)=\rad\left(\frac{|4A^3\cdot27B^2\cdot F(A,B)|}{g^3}\right).
\end{align*}

\begin{proposition}\label{prop:moment}
For every $s>1$ we have
\begin{equation*}
          \sum_{\substack{[E]\\j(E)\ne0,1728}}
              \frac{H(E)^{1/6}}{N_E^s}<\infty.
\end{equation*}
\end{proposition}
\begin{proof}
We first note that $AB\ne0$ if and only if $j(E)\notin\{0,1728\}$.
The local estimate we need is
\begin{equation}\label{eq:local}
 g R(u)d\ll |AB|N_E,\qquad
 \frac{H(E)^{1/6}}{N_E}\ll\frac{H_{\bP^1}(u)}{dR(u)} .
\end{equation}
Let $a := v_p(A)$ and $b := v_p(B)$.
The primitivity of $(A, B)$ implies that $v_p(g) \leq 13$ for $p = 2, 3$.
Therefore, for the first inequality, it suffices to show that 
\begin{align*}
    v_p(g R(u) d) \leq a + b + f_p
\end{align*}
for $p \geq 5$.
Suppose that $p \geq 5$ and  $f_p = 0$. 
By \eqref{eq:tame}, $p \nmid F$ and $v_p(g) = 0$.
Hence, if $p \mid R(u)d$, then $p \mid AB$.
So we have $v_p(gR(u)d) \leq a+b$.
When $p \geq 5$ and $f_p = 1$, $E$ has multiplicative reduction and $p \nmid AB$, so that $a = b = 0$. 
Since $R(u) d$ is square-free, we have $v_p(R(u)d) \leq 1$.
Let $p \geq 5$ and $f_p=2$.
Again by square-freeness of $R(u)d$, $v_p(g R(u) d) \leq \min(3a, 2b) + 1$.
If $\min(3a, 2b) + 1 > a + b + 2$, then both $3a$ and $2b$ are $\geq a + b+2$, which implies $a \geq 4, b \geq 6$.
This contradicts the primitivity of $(A, B)$.
This proves the first bound of \eqref{eq:local}.
Since $g = H(E)/H_{\bP^1}(u)$, we have
\begin{align*}
    \frac{H(E)}{H_{\bP^1}(u)} R(u) d \ll |AB| N_E \ll H(E)^{5/6}N_E
\end{align*}
which gives the second one.

If $u(A, B) = u(A', B')$, then $(A'/A)^3 = (B'/B)^2$.
Hence there is $r \in \bQ^\times$ such that
\begin{align*}
    A' = r^2 A, \qquad B' = r^3 B.
\end{align*}
Therefore, if two elliptic curves have the same $u$, then one is a quadratic twist of the other. 
In particular, $(A/t^2, |B|/t^3)$ is uniquely determined by $u$.

For a fixed $u$ and $d$, we want to bound the number of elliptic curves $E_{A, B}$ with given $u$ and $d$.
By the above discussion, this is bounded by the number of possibilities for $t$ and the sign of $B$.
Since $d \mid t \mid 6d R(u)$ and $t$ is square-free, there are at most $2 \cdot 2^{\omega(6R(u))}$ possibilities, where $\omega(n)$ denotes the number of distinct prime divisors of $n$.

Fix $s>1$ and choose a rational $0<\tau<(s-1)/(12s)$. Put $\delta\coloneqq(s-1)/6-2s\tau>0$. As $H(E)\ge H_{\bP^1}(u)$, \eqref{eq:local} gives
\begin{align*}
 \frac{H(E)^{1/6}}{N_E^s}
 =\left(\frac{H(E)^{1/6}}{N_E}\right)^s H(E)^{-(s-1)/6}
 \ll_s \left(\frac{H_{\bP^1}(u)}{dR(u)}\right)^s H(E)^{-(s-1)/6}
 \ll \frac{H_{\bP^1}(u)^{-\delta}}{d^s W_\tau(u)^s}.
\end{align*}
Summing over the isomorphism classes and applying the multiplicity bound for each $u$ and $d$ gives
\begin{align*}
 \sum_{\substack{[E]\\j(E)\ne 0,1728}}\frac{H(E)^{1/6}}{N_E^s}
 \ll_s \sum_{u\in U}\sum_{d\ge1}\frac{2^{\omega(6R(u))}H_{\bP^1}(u)^{-\delta}}{d^sW_\tau(u)^s}.
\end{align*}
Since $R(u)\le 2H_{\bP^1}(u)^3$, the standard divisor bound $2^{\omega(m)}\ll_\epsilon m^\epsilon$ with $\epsilon=\delta/3$ gives
\begin{align*}
 2^{\omega(6R(u))}\ll_\delta H_{\bP^1}(u)^\delta.
\end{align*}
Consequently,
\begin{align*}
 \sum_{\substack{[E]\\j(E)\ne 0,1728}}\frac{H(E)^{1/6}}{N_E^s}
 \ll_{s,\delta}\left(\sum_{d\ge1}\frac{1}{d^s}\right)\left(\sum_{u\in U}\frac{1}{W_\tau(u)^s}\right)<\infty,
\end{align*}
where the first series converges since $s>1$ and the second converges by Lemma~\ref{lem:spacing}.
\end{proof}

\begin{proposition}\label{prop:tails}
For every $\epsilon>0$ and $X\ge1$, the following bounds hold.
\begin{enumerate}
 \item Uniformly for $Y>0$,
 \begin{equation*}
  \#\{[E]:AB\ne0,\ N_E<X,\ H(E)/N_E>Y\}
  \ll_\epsilon X^{5/6+\epsilon}Y^{-1/6}.
 \end{equation*}
 \item $\#\{[E]:AB=0,\ N_E<X\}\ll_\epsilon X^{1/2+\epsilon}.$
\end{enumerate}
\end{proposition}
\begin{proof}
For (1), take $s=1+\epsilon$ in Proposition~\ref{prop:moment}.
For each class satisfying the stated conditions, we have
\begin{align*}
 \frac{H(E)^{1/6}}{N_E^{1+\epsilon}}
 =\left(\frac{H(E)}{N_E}\right)^{1/6}N_E^{-5/6-\epsilon}
 >Y^{1/6}X^{-5/6-\epsilon}.
\end{align*}
Summing over these classes gives the desired bound.

For (2), the nonzero coefficient $A$ or $B$ is fourth-power-free or sixth-power-free by primitivity.
Let $r$ be the product of the prime divisors greater than $3$ of the nonzero coefficient.
Since every prime dividing $r$ divides both $A$ and $B$, we have $r^2\mid N_E$ by \eqref{eq:tame}.
By primitivity, each prime dividing $r$ can occur in the nonzero coefficient with exponent at most $5$.
Since the exponents of $2$ and $3$ are also bounded, there are $O(5^{\omega(r)})$ possible values of the nonzero coefficient for each fixed $r$.
Summing over $r<\sqrt X$ and applying the divisor bound gives the desired estimate.
\end{proof}

\section{Proof of the main theorem}\label{sec:box}
For an elliptic curve $E$ with a primitive pair $(A, B)$, write
\begin{align*}
 q_E = q(A, B) \coloneqq \frac{16|F(A,B)|}{N_E},\qquad k_p\coloneqq v_p(16F)-f_p .
\end{align*}
For $(A,B)\in\bZ_p^2$ with $F(A,B)\ne0$,
we define $k_p$ in the same way, taking $f_p$
to be the local conductor exponent of $E_{A,B}/\bQ_p$.

Since $-16F(A,B)$ is the discriminant of the equation, Ogg's formula gives
\begin{align*}
 k_p=m_p-1+v_p(16F(A,B))-v_p(\Delta_{\min}(E)),
\end{align*}
where $m_p$ denotes the number of geometric irreducible components of the special fiber of the minimal proper regular model of $E$ at $p$.
Consequently, $k_p\ge0$ and $q_E=\prod_p p^{k_p}$ is a positive integer.
In particular, for a primitive pair $(A,B)$ and $p\ge5$, we have $k_p=m_p-1$.

Let $\mu_p$ be the Haar measure on $\bZ_p^2$ satisfying $\mu_p(\bZ_p^2) = 1$, and let
\begin{align*}
    \mu_p(j) := \mu_p\lbrb{\lcrc{ (A, B) \in \bZ_p^2 : 
    \begin{array}{cc}
    (A, B) \textrm{ is primitive at } p  \\
    F(A, B) \neq 0, k_p = j
    \end{array}
    }}.
\end{align*} 
For $p\ge5$, we use the local densities of the Kodaira--N\'eron types given in \cite[Theorem~1.4]{CJ23}, multiplied by $1-p^{-10}$ to account for our normalization.
For $j\ge1$, the types $I_{j+1}$ and $I_{j-4}^*$ (the latter for $j\ge5$) each have density $p^{-j-1}(1-p^{-1})^2$.
The remaining types with $k_p=j$ have density $O(p^{-j-1})$.
For $p=2,3$, the corresponding estimates follow from \cite[Tables~4.2--4.3]{Cow25}.
Consequently, for $j\ge1$,
\begin{equation}\label{eq:density}
 \mu_p(j)\ll
 \begin{cases}
 p^{-j-1}&p\ge5,\\
 p^{-j}&p=2,3.
 \end{cases}
\end{equation}

Define
\begin{equation}\label{eq:constant}
 V_\infty\coloneqq \vol\{(a,b)\in\bR^2:0<|4a^3+27b^2|<1\},\qquad
 c \coloneqq 16^{-5/6}V_\infty
             \prod_p\left(\sum_{j\ge0}p^{5j/6}\mu_p(j)\right).
\end{equation}
Since the set $F(A,B)=0$ has measure zero, we have
\begin{align*}
 \sum_{j\ge0}\mu_p(j)=1-p^{-10}.
\end{align*}
By \eqref{eq:density}, each Euler factor in \eqref{eq:constant} is finite and positive.
Moreover, for $p\ge5$, we have
\begin{align*}
 \sum_{j\ge0}p^{5j/6}\mu_p(j)
 &=1-p^{-2}+O\left(\sum_{j\ge1}p^{-1-j/6}\right) =1+O(p^{-7/6}).
\end{align*}
Thus the Euler product in \eqref{eq:constant} converges to a positive real number.

We temporarily allow all integral pairs $(A,B)$ with $F(A,B)\ne0$.
Write $(A,B)=(\ell^4 A_0,\ell^6 B_0)$ with $(A_0,B_0)$ primitive and an integer $\ell\ge1$, and let $E=E_{A_0,B_0}$.
Thus $H(A,B)=\ell^{12}H(E)$ and
\begin{align*}
 q(A,B)=\frac{16|F(A,B)|}{N_E}=\ell^{12}q_E.
\end{align*}

For a positive integer $d$, let $\mathcal P_d$ be the condition that $(A,B)$ is primitive at every prime $p$ with $p^4\mid d$.
Equivalently, $\mathcal P_d$ holds if no prime $p$ satisfies simultaneously $p^4\mid d$, $p^4\mid A$ and $p^6\mid B$.
Write $\mathbf1$ for an indicator function and $\mu$ for the M\"obius function.
Let $1\le Q\le X^{1/2}$ and put $Z\coloneqq XQ$.
We define the truncated sum
\begin{align*}
 S(X,Q)\coloneqq
 \sum_{\substack{(A,B)\in\bZ^2\\ ABF\ne0,\ H(A,B)\le Z}}
 \sum_{\substack{r\mid q(A,B)\\r\le Q}}
 \sum_{d\mid r}
 \mu(r/d)\,\mathbf1_{\mathcal P_d}\,\mathbf1_{16|F(A,B)|<dX}.
\end{align*}

\begin{proposition}\label{prop:truncation}
For every $\epsilon>0$ we have
\begin{equation*}
 N(X)=S(X,Q)+O_\epsilon\left(X^{5/6+\epsilon}Q^{-1/6}\right)
\end{equation*}
uniformly for $1\le Q\le X^{1/2}$.
\end{proposition}
\begin{proof}
We first establish the identity
\begin{equation}\label{eq:inversion}
 \mathbf1_{\ell=1,\,N_E<X}
 =\sum_{r\mid q(A,B)}\sum_{d\mid r}
 \mu(r/d)\,\mathbf1_{\mathcal P_d}\,\mathbf1_{16|F(A,B)|<dX}.
\end{equation}
Indeed, interchanging the order of summation and using
\begin{align*}
 \sum_{\substack{d \mid r\mid q(A,B)}}\mu(r/d)
 =\mathbf1_{d=q(A,B)},
\end{align*}
we see that the right-hand side of \eqref{eq:inversion} equals
\begin{align*}
 \mathbf1_{\mathcal P_{q(A,B)}}\,\mathbf1_{16|F(A,B)|<q(A,B)X}.
\end{align*}
If $\ell\ne1$, every prime $p$ dividing $\ell$ satisfies $p^4\mid q(A,B)$, $p^4\mid A$ and $p^6\mid B$.
Hence $\mathcal P_{q(A,B)}$ does not hold.
Conversely, if $\ell=1$, then $(A,B)$ is primitive and $\mathcal P_{q(A,B)}$ holds.
Thus $\mathbf1_{\ell = 1} = \mathbf1_{\cP_{q(A, B)}}$.
Since $16|F(A,B)|=q(A,B)N_E$, we have $\mathbf1_{16|F(A,B)|<q(A,B)X}=\mathbf1_{N_E<X}$.
This proves \eqref{eq:inversion}.

Summing \eqref{eq:inversion} over all integral pairs $(A, B)$ with $F\ne0$, we obtain $N(X)$. We decompose this sum into three parts corresponding to $AB\neq 0$ with $H(A,B)\leq Z$, $AB\neq 0$ with $H(A,B)>Z$, and $AB=0$, respectively. Since $Z=XQ$, Proposition~\ref{prop:tails}(1) gives
\begin{align*}
 \#\{[E]:AB\ne0,\ N_E<X,\ H(E)>Z\}
 &\le \#\{[E]:AB\ne0,\ N_E<X,\ H(E)/N_E>Q\}\\
 &\ll_\epsilon X^{5/6+\epsilon}Q^{-1/6}.
\end{align*}
By Proposition~\ref{prop:tails}(2), the curves with $AB=0$ contribute $O_\epsilon(X^{1/2+\epsilon})$, which is absorbed into the same error term since $Q\le X^{1/2}$ gives $X^{5/6}Q^{-1/6}\ge X^{3/4}$.
Consequently,
\begin{align*}
 N(X)=
 \sum_{\substack{(A,B)\in\bZ^2\\ABF\ne0,\ H(A,B)\le Z}}
 \mathbf1_{\ell=1,\,N_E<X}
 +O_\epsilon(X^{5/6+\epsilon}Q^{-1/6}).
\end{align*}
Applying \eqref{eq:inversion} and recalling the definition of $S(X,Q)$, we obtain
\begin{align} \label{eq:NminusS}
 N(X)-S(X,Q)
 &=\sum_{\substack{(A,B)\in\bZ^2\\ABF\ne0,\ H(A,B)\le Z}}
 \sum_{\substack{r\mid q(A,B)\\r>Q}}
 \sum_{d\mid r}
 \mu(r/d)\,\mathbf1_{\mathcal P_d}\,\mathbf1_{16|F(A,B)|<dX} +O_\epsilon(X^{5/6+\epsilon}Q^{-1/6}).
\end{align}

Consider a nonzero summand of the triple sum on the right-hand side of \eqref{eq:NminusS}.
Then $r/d$ is square-free, $\mathcal P_d$ holds and $16|F(A,B)|<dX$. If $p\mid\ell$, then $p^4\mid A$ and $p^6\mid B$, so $\mathcal P_d$ implies $v_p(d)\le3$.
Since $r/d$ is square-free, we obtain $v_p(r)\le v_p(d)+1\le4$.
On the other hand, if $p\nmid\ell$, then $r\mid q(A,B)=\ell^{12}q_E$ implies $v_p(r)\le v_p(q_E)$.
Combining these two cases, we have $r\mid\ell^4q_E.$
Since $d\mid r$, it follows that
\begin{align*}
 \ell^{12}q_E N_E=16|F(A,B)|<dX\le rX\le\ell^4q_E X.
\end{align*}
Hence $N_E<X/\ell^8$.
Moreover, since $Q<r\le\ell^4q_E$ and $q_E = 16|F(A_0,B_0)|/N_E\le 32H(E)/N_E$, we obtain
\begin{align*}
 \frac{H(E)}{N_E}\ge\frac{q_E}{32}>\frac{Q}{32\ell^4}.
\end{align*}
Thus every nonzero summand of the triple sum in \eqref{eq:NminusS} satisfies
\begin{align*}
 N_E<\frac{X}{\ell^8},\qquad \frac{H(E)}{N_E}>\frac{Q}{32\ell^4}.
\end{align*}
In particular, since $N_E\ge1$, we have $\ell^8<X$.

For each $\ell$ and isomorphism class $[E]$, there is a unique corresponding pair $(A,B)=(\ell^4A_0,\ell^6B_0)$.
Since $q(A,B)\le32Z\le32X^{3/2}$, the divisor bound gives
\begin{align*}
 \sum_{r\mid q(A,B)}\sum_{d\mid r}1\ll_\epsilon X^{\epsilon/2}.
\end{align*}
As each summand has absolute value at most one, dropping the height condition $H(A,B)\le Z$ in the count of isomorphism classes gives
\begin{align*}
 |N(X)-S(X,Q)|
 &\ll_\epsilon X^{5/6+\epsilon}Q^{-1/6} +X^{\epsilon/2}\sum_{\ell^8<X}
 \#\left\{[E]:A_0B_0\ne0,\ N_E<\frac{X}{\ell^8},\
 \frac{H(E)}{N_E}>\frac{Q}{32\ell^4}\right\}.
\end{align*}
By Proposition \ref{prop:tails}(1) with $\epsilon/2$ in place of $\epsilon$, the second term is
\begin{align*}
 &\ll_\epsilon X^{\epsilon/2}\sum_{\ell^8<X}
 \left(\frac{X}{\ell^8}\right)^{5/6+\epsilon/2}
 \left(\frac{Q}{32\ell^4}\right)^{-1/6}
 \ll_\epsilon X^{5/6+\epsilon}Q^{-1/6}
 \sum_{\ell\ge1}\ell^{-6}
 \ll_\epsilon X^{5/6+\epsilon}Q^{-1/6}.
\end{align*}
\end{proof}

For $d\mid r$ with $r/d$ square-free, let $\rho(r,d)$ denote the product of the local Haar measures of the conditions
\begin{equation}\label{eq:conditions}
 r\mid q(A,B),\qquad \mathcal P_d.
\end{equation}
More precisely, we define
\begin{align*}
R_p(r, d) := \left\{(A,B)\in\bZ_p^2:
 \begin{array}{l}
 F(A,B)\ne0,\quad k_p\ge v_p(r),\\
 (A,B)\text{ is primitive at }p\text{ if }p^4\mid d
 \end{array}
 \right\}\qquad 
 \rho(r,d)\coloneqq\prod_{p\mid r}\mu_p(R_p(r, d))
\end{align*}

\begin{lemma}\label{lem:rows}
Let $d\mid r$ with $r/d$ square-free.
\begin{enumerate}
\item 
For each fixed nonzero integer $A$, the conditions \eqref{eq:conditions} on pairs with $ABF\ne0$ are determined by the residue class of $B$ modulo $Cr^2$, where $C$ is an absolute positive integer.
Let $w_{r,d}(A)$ denote the proportion of admissible residue classes modulo $Cr^2$, and set $w_{r,d}(0)=w_{r,d}(Cr)$.
Then $w_{r,d}(A)$ is periodic with period $Cr$ and satisfies
\begin{align*}
 \frac{1}{Cr}\sum_{A\bmod Cr}w_{r,d}(A)=\rho(r,d).
\end{align*}

\item For every $0<\sigma<1$, we have
\begin{equation*}
 \sum_{r\ge1}r^\sigma\!\!\sum_{\substack{d\mid r\\r/d\ {\rm squarefree}}}
 \rho(r,d)<\infty.
\end{equation*}
\end{enumerate}
\end{lemma}

\begin{proof}
(1) Fix a prime $p$ with $p^k\parallel r$.
Since $r/d$ is square-free, $v_p(d) = k-1$ or $k$.

We first consider the nonprimitive pairs at $p$.
A nonprimitive pair $(A,B)$ at $p$ with $F(A,B)\ne0$ belongs to $R_p(r,d)$ if and only if $v_p(d)<4$, since in this case $k\le4$ and $k_p\ge12$.

We next consider the primitive pairs at $p$.
For $p\ge5$, by \eqref{eq:tame}, the condition $k_p\ge k$ is equivalent to
\begin{align*}
 \begin{cases}
 p^{k+1}\mid F(A,B)&\text{if }p\nmid A,\\
 p^{k+2}\mid F(A,B)&\text{if }p\mid A.
 \end{cases}
\end{align*}
These divisibility conditions also hold for nonprimitive pairs when $v_p(d)<4$, since then $k\le4$ and $p^{12}\mid F(A,B)$.

If $p\nmid A$, the first condition has either two solutions for $B$ modulo $p^{k+1}$ or none, according to the residue class of $A$ modulo $p$, by Hensel's lemma.
Since $k+1\le2k$, the condition is determined by $B$ modulo $p^{2k}$, and the number of admissible residue classes depends only on $A$ modulo $p$.

If $p\mid A$, replacing $A$ by $A+p^k$ preserves $A^3$ modulo $p^{k+2}$.
For $k=1$, the second condition is equivalent to $p^2\mid B$.
For $k\ge2$, we have $k+2\le2k$.
Thus in either case the condition is determined by $B$ modulo $p^{2k}$, and the number of admissible residue classes depends only on $A$ modulo $p^k$.

When $v_p(d)\ge4$, we also impose the primitivity condition, which is determined by $A$ modulo $p^k$ and $B$ modulo $p^{2k}$.

For $p=2,3$, both local conditions are determined modulo $p^{k+10}$.
Indeed, for primitive pairs it suffices to exclude the rows with $j=k_p<k$ in \cite[Tables~4.2--4.3]{Cow25}.
For each such row, the modulus $m_T$ divides $p^{j+10}$.

Combining these local conditions by the Chinese remainder theorem, we may take $C=6^{10}$.
For nonzero integers $A$, the proportion of admissible residue classes depends only on $A$ modulo $Cr$.
Thus our definition of $w_{r,d}(0)$ makes $w_{r,d}$ periodic with period $Cr$.
Since the coordinate axes and the locus $F=0$ have Haar measure zero, by the normalization of the Haar measures and the Chinese remainder theorem, we have
\begin{align*}
 \rho(r,d)=\frac{1}{Cr^2}\sum_{A\bmod Cr^2}w_{r,d}(A)
 =\frac{1}{Cr}\sum_{A\bmod Cr}w_{r,d}(A),
\end{align*}
where the last equality follows from the periodicity of $w_{r,d}(A)$.

(2) Let $p^k\parallel r$ and suppose that $F(A,B)\neq 0$.
A primitive pair at $p$ belongs to $R_p(r,d)$ if and only if $k_p\ge k$, whereas a nonprimitive pair belongs to $R_p(r,d)$ if and only if $v_p(d)<4$, by (1).
Since the set of nonprimitive pairs has measure $p^{-10}$, we obtain
\begin{align*}
 \mu_p(R_p(r,d))=\sum_{j\ge k}\mu_p(j)+\mathbf1_{v_p(d)<4}\,p^{-10}.
\end{align*}
By \eqref{eq:density} and the fact that $v_p(d)<4$ implies $k\le4$, we have
\begin{align*}
 \mu_p(R_p(r,d))\ll
 \begin{cases}
 p^{-k-1}&p\ge5,\\
 p^{-k}&p=2,3.
 \end{cases}
\end{align*}
Since $R_p(r,d)$ depends only on $v_p(r)$ and $v_p(d)$, we have
\begin{align*}
 \rho(r,d)=\prod_{p\mid r}\rho(p^{v_p(r)},p^{v_p(d)}).
\end{align*}
The square-free condition on $r/d$ gives
\begin{align*}
 \sum_{\substack{d\mid r\\r/d\ {\rm square\text{-}free}}}\rho(r,d)
 =\prod_{p^k\parallel r}\left(\rho(p^k,p^{k-1})+\rho(p^k,p^k)\right).
\end{align*}
Consequently, by multiplicativity,
\begin{align*}
 &\sum_{r\ge1}r^\sigma\sum_{\substack{d\mid r\\r/d\ {\rm square\text{-}free}}}\rho(r,d) =\prod_p\left(1+\sum_{k\ge1}p^{k\sigma}\left(\rho(p^k,p^{k-1})+\rho(p^k,p^k)\right)\right).
\end{align*}
For $0<\sigma<1$, the factors at $p=2,3$ are finite, while each factor at $p\ge5$ is
\begin{align*}
 1+O_\sigma\left(\sum_{k\ge1}p^{-k(1-\sigma)-1}\right)
 =1+O_\sigma(p^{-2+\sigma}).
\end{align*}
Hence the Euler product converges, proving (2).
\end{proof}

\begin{proposition}\label{prop:asymptotic}
For every $\epsilon>0$, we have
\begin{equation*}
 S(X,Q)=c X^{5/6}+O_\epsilon\left(X^\epsilon\left(X^{5/6}Q^{-1/6}+X^{1/3}Q^{4/3}\right)\right)
\end{equation*}
uniformly for $1\le Q\le X^{1/2}$, where $c$ is defined in \eqref{eq:constant}.
\end{proposition}

\begin{proof}
For $d\mid r\le Q$ with $r/d$ square-free, put $Y\coloneqq dX/16$ and recall that $Z=XQ$.
Let
\begin{align*}
 D(Y,Z)\coloneqq\{(a,b)\in\bR^2:ab\ne0,\ 0<|F(a,b)|<Y,\ H(a,b)\le Z\},
\end{align*}
and define
\begin{align*}
 T_{r,d}(X,Q)\coloneqq
 \#\{(A,B)\in D(Y,Z)\cap\bZ^2:r\mid q(A,B),\ \mathcal P_d\}.
\end{align*}
Interchanging the order of summation in the definition of $S(X,Q)$, we obtain
\begin{equation}\label{eq:S-lattice}
 S(X,Q)=\sum_{r\le Q}\sum_{\substack{d\mid r\\r/d\ {\rm squarefree}}}\mu(r/d)T_{r,d}(X,Q).
\end{equation}

We first compute the volume of $D(Y,Z)$.
By the change of variables $(a,b)=(Y^{1/3}u,Y^{1/2}v)$, we have
\begin{align*}
 \vol\{(a,b)\in\bR^2:0<|F(a,b)|<Y\}=V_\infty Y^{5/6},
\end{align*}
where $V_\infty$ is defined in \eqref{eq:constant}.

Let $L_Y(a)$ denote the length of the vertical section of $\{(a,b)\in\bR^2:0<|F(a,b)|<Y\}$ at $a$, and let $L(a)$ denote that of $D(Y,Z)$.
For $4|a|^3>2Y$, we have $L_Y(a)=0$ if $a>0$, while if $a<0$, we have
\begin{align*}
 L_Y(a)&=\frac{2}{\sqrt{27}}\left(\sqrt{4|a|^3+Y}-\sqrt{4|a|^3-Y}\right)
 \ll Y|a|^{-3/2}.
\end{align*}
Since the part of the region with $4|a|^3\le2Y$ is bounded, we obtain $0<V_\infty<\infty$.

If $H(a,b)>Z$ and $|F(a,b)|<Y$, then $4|a|^3>Z-Y$.
Since $Y\le Z/16$ and the coordinate axes have measure zero, we obtain
\begin{align*}
 V_\infty Y^{5/6}-\vol D(Y,Z)
 &=\int_{\bR}\left(L_Y(a)-L(a)\right)\,da
 \le \int_{4|a|^3>Z-Y}L_Y(a)\,da
 \ll Y\int_{((Z-Y)/4)^{1/3}}^\infty a^{-3/2}\,da\\
 & \ll YZ^{-1/6}.
\end{align*}
Consequently,
\begin{equation}\label{eq:volume}
 \vol D(Y,Z)=V_\infty Y^{5/6}+O(YZ^{-1/6}).
\end{equation}

We next estimate $T_{r,d}(X,Q)$ using Lemma \ref{lem:rows} (1).
For simplicity, write $w(A)=w_{r,d}(A)$ and $\rho=\rho(r,d)$.
For each fixed nonzero integer $A$, there are $Cr^2w(A)$ residue classes of $B$ modulo $Cr^2$ satisfying \eqref{eq:conditions} among pairs with $ABF\ne0$.
Since the vertical section at each non-zero $A$ consists of a bounded number of intervals and has total length $L(A)$, each admissible residue class contributes $L(A)/(Cr^2)+O(1)$ integer values of $B$.
Since the vertical section at $A=0$ is empty, we have $L(0)=0$.
Hence, including the term $A=0$ in the main sum and the nonnegative error bound, we obtain
\begin{align*}
 T_{r,d}(X,Q)
 &=\sum_{|A|\le Z^{1/3}}Cr^2w(A)\left(\frac{L(A)}{Cr^2}+O(1)\right) =\sum_{|A|\le Z^{1/3}}w(A)L(A)
 +O\left(r^2\sum_{|A|\le Z^{1/3}}w(A)\right).
\end{align*}

Since $w$ is nonnegative and periodic with period $Cr$ and mean $\rho$, for any interval $I$ of length $h$ we have
\begin{align*}
 \sum_{A\in I\cap\bZ}w(A)=\rho h+O(\rho r).
\end{align*}
Moreover, $L(a)$ has total variation $O(Z^{1/2})$, since the endpoints of the vertical sections lie on a bounded number of monotone branches of $27b^2=c-4a^3$ for $c=0,\pm Y$, or on horizontal lines.
By partial summation, we obtain
\begin{align*}
 \sum_{|A|\le Z^{1/3}}w(A)L(A)
 &=\rho\int_{\bR}L(a)\,da+O(\rho rZ^{1/2}) =\rho\vol D(Y,Z)+O(\rho rZ^{1/2}).
\end{align*}
Also, since $r\le Q\le Z^{1/3}$, we have
\begin{align*}
 r^2\sum_{|A|\le Z^{1/3}}w(A)
 \ll \rho r^2(Z^{1/3}+r)
 \ll \rho r^2Z^{1/3}.
\end{align*}
Combining these estimates with \eqref{eq:volume} and recalling that $Y=dX/16$, we obtain
\begin{equation}\label{eq:lattice-count}
\begin{aligned}
 T_{r,d}(X,Q)
 &=16^{-5/6}V_\infty(dX)^{5/6}\rho(r,d) +O\left(\rho(r,d)\left(dXZ^{-1/6}+rZ^{1/2}+r^2Z^{1/3}\right)\right).
\end{aligned}
\end{equation}

Substituting \eqref{eq:lattice-count} into \eqref{eq:S-lattice}, we have
\begin{align*}
 S(X,Q)
 &=16^{-5/6}V_\infty X^{5/6}
 \sum_{r\le Q}\sum_{\substack{d\mid r\\r/d\ {\rm squarefree}}}
 \mu(r/d)d^{5/6}\rho(r,d)\\
 &\quad+O\left(\sum_{r\le Q}\sum_{\substack{d\mid r\\r/d\ {\rm squarefree}}}
 \rho(r,d)\left(dXZ^{-1/6}+rZ^{1/2}+r^2Z^{1/3}\right)\right).
\end{align*}
For $0<\epsilon<1/6$, Lemma~\ref{lem:rows} (2) with $\sigma=1-\epsilon$ gives
\begin{align*}
 \sum_{r\le Q}r\sum_{\substack{d\mid r\\r/d\ {\rm squarefree}}}\rho(r,d)
 &\le Q^\epsilon\sum_{r\ge1}r^{1-\epsilon}
 \sum_{\substack{d\mid r\\r/d\ {\rm squarefree}}}\rho(r,d)
 \ll_\epsilon Q^\epsilon.
\end{align*}
Since $d\le r\le Q$, the error term is therefore
\begin{align*}
 \ll_\epsilon X^\epsilon\left(XZ^{-1/6}+Z^{1/2}+QZ^{1/3}\right).
\end{align*}
Furthermore, by the same lemma,
\begin{align*}
 \sum_{r>Q}\sum_{\substack{d\mid r\\r/d\ {\rm squarefree}}}
 d^{5/6}\rho(r,d)
 &\le Q^{-1/6+\epsilon}
 \sum_{r>Q}r^{1-\epsilon}
 \sum_{\substack{d\mid r\\r/d\ {\rm squarefree}}}\rho(r,d) \ll_\epsilon Q^{-1/6+\epsilon}.
\end{align*}
Extending the main term to all $r\ge1$, we obtain
\begin{align*}
 S(X,Q)
 &=16^{-5/6}V_\infty X^{5/6}
 \sum_{r\ge1}\sum_{\substack{d\mid r\\r/d\ {\rm squarefree}}}
 \mu(r/d)d^{5/6}\rho(r,d)\\
 &\quad+O_\epsilon\left(X^\epsilon\left(XZ^{-1/6}+Z^{1/2}+QZ^{1/3}+X^{5/6}Q^{-1/6}\right)\right).
\end{align*}
Since $Z=XQ$ and $1\le Q\le X^{1/2}$, we have
\begin{align*}
 XZ^{-1/6}=X^{5/6}Q^{-1/6},\qquad
 Z^{1/2}\le X^{5/6}Q^{-1/6},\qquad
 QZ^{1/3}=X^{1/3}Q^{4/3}.
\end{align*}
Thus the error term is of the desired order.

It remains to identify the leading constant.
By multiplicativity and absolute convergence, we have
\begin{align*}
 &\sum_{r\ge1}\sum_{\substack{d\mid r\\r/d\ {\rm squarefree}}}
 \mu(r/d)d^{5/6}\rho(r,d) =\prod_p\left(1+\sum_{k\ge1}
 \left(p^{5k/6}\rho(p^k,p^k)-p^{5(k-1)/6}\rho(p^k,p^{k-1})\right)\right).
\end{align*}
To evaluate each Euler factor, recall that $\rho(p^k,p^i)=\mu_p(R_p(p^k,p^i))$ for $k\ge1$ and $i\in\{k-1,k\}$.
Hence the Euler factor at $p$ is
\begin{align*}
 \int_{\bZ_p^2}\left[1+\sum_{k\ge1}\left(
 p^{5k/6}\mathbf1_{R_p(p^k,p^k)}
 -p^{5(k-1)/6}\mathbf1_{R_p(p^k,p^{k-1})}
 \right)\right]d\mu_p(A,B).
\end{align*}
For a primitive pair $(A,B)$ with $k_p=j$, the integrand is
\begin{align*}
 1+\sum_{k=1}^j\left(p^{5k/6}-p^{5(k-1)/6}\right)=p^{5j/6}.
\end{align*}
As in the proof of Lemma \ref{lem:rows} (1), for a pair $(A,B)$ that is nonprimitive at $p$ with $F(A,B)\ne0$, we have $k_p\ge12$, and the primitivity condition is imposed precisely when $v_p(d)\ge4$.
Hence the integrand is
\begin{align*}
 1+\sum_{k=1}^3\left(p^{5k/6}-p^{5(k-1)/6}\right)-p^{15/6}=0.
\end{align*}
Since the set $F(A,B)=0$ has measure zero, it follows that
\begin{align*}
 \sum_{r\ge1}\sum_{\substack{d\mid r\\r/d\ {\rm squarefree}}}
 \mu(r/d)d^{5/6}\rho(r,d)
 =\prod_p\left(\sum_{j\ge0}p^{5j/6}\mu_p(j)\right).
\end{align*}
The desired result now follows from the definition of $c$ in \eqref{eq:constant}.
\end{proof}

\begin{proof}[Proof of Theorem~\ref{thm:main}]
Combining Propositions~\ref{prop:truncation} and~\ref{prop:asymptotic}, we obtain
\begin{align*}
 N(X)=c X^{5/6}
 +O_\epsilon\left(X^\epsilon\left(X^{5/6}Q^{-1/6}+X^{1/3}Q^{4/3}\right)\right)
\end{align*}
for $1\le Q\le X^{1/2}$. Taking $Q=X^{1/3}$ makes both terms in parentheses equal to $X^{7/9}$, proving the theorem.
\end{proof}

\end{document}